\documentclass[11pt,a4paper]{amsart}
\usepackage[T1]{fontenc}
\usepackage[utf8]{inputenc}
\usepackage{lmodern}
\usepackage[a4paper,margin=30mm]{geometry}
\usepackage{amssymb,mathtools}
\usepackage[expansion=false]{microtype}
\usepackage{enumitem,tikz-cd}
\usepackage[hidelinks]{hyperref}
\numberwithin{equation}{section}
\newtheorem{maintheorem}{Theorem}

\newtheorem{theorem}{Theorem}[section]
\newtheorem{proposition}[theorem]{Proposition}
\newtheorem{lemma}[theorem]{Lemma}
\newtheorem{corollary}[theorem]{Corollary}
\theoremstyle{definition}
\newtheorem{definition}[theorem]{Definition}
\theoremstyle{remark}
\newtheorem{remark}[theorem]{Remark}
\DeclareMathOperator{\Diff}{Diff}
\DeclareMathOperator{\MCG}{MCG}

\DeclareMathOperator{\Stab}{Stab}
\DeclareMathOperator{\Bun}{Bun}
\DeclareMathOperator{\Th}{Th}
\DeclareMathOperator{\PD}{PD}
\DeclareMathOperator{\im}{Im}

\DeclareMathOperator{\id}{id}
\DeclareMathOperator{\pr}{pr}
\DeclareMathOperator{\Aut}{Aut}
\DeclareMathOperator{\SW}{SW}
\DeclareMathOperator{\Ad}{Ad}
\newcommand{\SpinC}{\operatorname{Spin}^{c}}
\newcommand{\CP}{\mathbb{CP}}
\newcommand{\R}{\mathbb R}
\newcommand{\C}{\mathbb C}
\newcommand{\Z}{\mathbb Z}
\newcommand{\eps}[1]{\underline{\mathbb R}^{\,#1}}
\newcommand{\hyp}{\mathrm{hyp}}
\newcommand{\ab}{\mathrm{ab}}
\newcommand{\Sph}{\mathbb S}
\newcommand{\Mt}{MT\theta^{\hyp}(6)}
\newcommand{\Ms}{MT\bar\theta^{\hyp}}
\title[Extending diffeomorphisms of hypersurfaces]{Extending diffeomorphisms of projective hypersurfaces}
\author{Xiaoyi Chen}
\address{Academy of Mathematics and Systems Science, Chinese Academy of Sciences, Beijing 100190, China}
\email{chenxiaoyi@amss.ac.cn}
\date{December 1, 2026}

\begin{document}
\begin{abstract}
We study the extension of diffeomorphisms of smooth homogeneous projective
hypersurfaces to the ambient projective space. For a surface in
$\CP^3$, we prove that a diffeomorphism admits an orientation-preserving
extension if and only if it preserves the hyperplane class.
For a threefold of degree at least 3 in $\CP^4$, we prove that an
orientation-preserving diffeomorphism extends if and only if its
mapping class is realised by geometric monodromy. The proof for surfaces
uses cohomological monodromy, Seiberg--Witten invariants and smooth
pseudo-isotopy. For threefolds, we construct a bordism from a homotopy
of sections and use it to show that the Randal-Williams monodromy
obstruction vanishes for every extendable orientation-preserving
diffeomorphism.
\end{abstract}
\maketitle

\section{Introduction}

Let $X\subset\CP^{n+1}$ be a smooth hypersurface defined by a
homogeneous polynomial $P$ of degree $d$. We ask which
orientation-preserving diffeomorphisms of $X$ extend over the inclusion
$i:X\hookrightarrow\CP^{n+1}$ to diffeomorphisms of the ambient
projective space. We study this problem for $n=2$ and $3$, and write
$\MCG(X)=\pi_0\Diff^+(X)$. The orientation required of the ambient
extension is specified in each statement below.

For a smooth plane curve $C\subset\CP^2$ of degree $d$, Hirose showed that every
orientation-preserving mapping class extends if $d=3$ or $4$, whereas
for odd $d\geq5$ every extendable class preserves the Rokhlin quadratic
form on $H_1(C;\mathbb Z/2)$~\cite[Theorems~4.2 and~4.3]{Hirose2005}.
For $d = 5$ this condition is also sufficient.
By Salter's monodromy
theorem~\cite[Theorem~1.2]{Salter2025}, when $d = 5$, every class preserving the form
occurs as monodromy and hence extends by isotopy extension.
Lehman~\cite[Theorem~B]{Lehman2026} determined the extendable subgroup
after adding one trivial handle to $C$. For even $d$ every
orientation-preserving mapping class of the stabilized surface extends.
For odd $d$ the extendable classes are exactly those preserving its
Rokhlin quadratic form.
For the original curve $C$ of degree $d\geq5$, Lehman and Lewis determined the topological extendable subgroup~\cite[Corollary~B]{LehmanLewis2026}.
For even $d$ every orientation-preserving mapping class of $C$ extends to an ambient homeomorphism, and for odd $d$ exactly those preserving its Rokhlin quadratic
form extend.

Beauville~\cite{Beauville1986} determines the cohomological monodromy
of universal families of hypersurfaces, while
Randal-Williams~\cite{RW} determines the full monodromy image for
threefolds. We relate these results to extension over the fixed
projective embedding. For surfaces, we obtain a criterion in terms
of the hyperplane class. For threefolds, we identify the extendable
subgroup with the monodromy image by proving that an ambient
extension forces the Randal-Williams obstruction to vanish.

Our first result concerns surfaces. Write
$h=c_1(\mathcal O_X(1))$ for the hyperplane class.

\begin{maintheorem}\label{thm:surface}
Let $X\subset\CP^3$ be a smooth homogeneous hypersurface of degree $d\geq1$,
and let $f:X\to X$ be an orientation-preserving diffeomorphism. Then $f$ extends to an
orientation-preserving self-diffeomorphism of $\CP^3$ if and only if
$f^*h=h$. Equivalently, the condition is
$f^*c_1(\nu_{X/\CP^3})=c_1(\nu_{X/\CP^3})$.
\end{maintheorem}

\begin{corollary}\label{cor:surface-extension}
Let $X\subset\CP^3$ be a smooth homogeneous hypersurface of degree
$d\geq1$, and let $f:X\to X$ be an orientation-preserving
diffeomorphism. Then $f$ extends to a diffeomorphism of $\CP^3$
if and only if $f^*h=\pm h$. The extension preserves orientation
when $f^*h=h$ and reverses orientation when $f^*h=-h$.
In particular, every orientation-preserving diffeomorphism of $X$
extends when $d=1,2$ or $d\geq5$.
\end{corollary}
\begin{proof}
Clearly an ambient diffeomorphism acts on $H^2(\CP^3;\Z)$ by multiplication
by $\pm1$. 
Thus $f^*h = \pm h$.
The case $f^*h=h$
follows from Theorem~\ref{thm:surface}.

Suppose that $f^*h=-h$ and first take $X$ to be the Fermat surface.
Let $C$ be complex conjugation on $\CP^3$ and put $c=C|_X$.
Then $c$ preserves the orientation of $X$ and satisfies $c^*h=-h$,
so $(c\circ f)^*h=h$. By Theorem~\ref{thm:surface}, $c\circ f$
has an orientation-preserving ambient extension $G$.
The orientation-reversing diffeomorphism $C\circ G$ extends $f$.
Fibre transport and ambient isotopy extension give the conclusion
for an arbitrary smooth degree-$d$ surface, as in
Lemma~\ref{lem:fermat-reduction}.

For $d=1,2$, we have $X\cong\CP^2,\CP^1\times\CP^1$,
respectively. 
It is known that $H^2(\CP^2;\Z)\cong \Z\{h\}$ when $d = 1$. 
For $d = 2$, we have $H^2(\CP^1\times \CP^1;\Z)\cong \Z\{a, b\}$ and $h = a+ b$.
An easy argument by the intersection form implies that every
orientation-preserving diffeomorphism satisfies $f^*h=\pm h$.
For $d\geq5$, Friedman--Morgan's invariance of the canonical class
up to sign~\cite[Corollary~1.3]{FM1997} gives
$f^*c_1(K_X)=\pm c_1(K_X)$.
Since $c_1(K_X)=(d-4)h$ and $H^2(X;\Z)$ is torsion-free,
we again obtain $f^*h=\pm h$.
\end{proof}

\begin{remark}\label{rem:quartic-extensions}
For $d=4$, the subgroup of $\pi_0\Diff^+(X)$ fixing $h$ is infinite.
Indeed, the primitive cohomology lattice splits as
\[
 h^\perp\cong U^{\oplus2}\oplus E_8(-1)^{\oplus2}\oplus\langle-4\rangle
\]
by~\cite[Lemma~2.11]{GHS2013}, where $U$ is the hyperbolic plane.
Choose a nonzero isotropic vector $e$ in a $U$ summand and a vector
$r$ of square $-2$ in an $E_8(-1)$ summand. Then the classes $r+me$,
$m\in\Z$, all have square $-2$ and are pairwise distinct up to sign.
Friedman--Morgan's realisation of their reflections by
diffeomorphisms~\cite[Chapter~II, Theorem~6.6 and the following note]{FM1994}
gives infinitely many distinct mapping classes fixing $h$, all of
which extend by Theorem~\ref{thm:surface}.
\end{remark}

To prove sufficiency, we first observe that $f^*h = h$
forces $f$ to preserve the complex orientation of $X$. By Beauville's
computation of the cohomological monodromy group, and the naturality
and nonvanishing of the canonical Seiberg--Witten invariant, there is
a geometric monodromy with the same action on $H^2(X;\Z)$ as $f$.
By Kreck's classification, composing $f$ with the inverse of this
monodromy gives a diffeomorphism smoothly pseudo-isotopic to $\id_X$.
Finally, Hatcher's extension lemma gives an ambient extension.

For threefolds, we focus on geometric monodromy. Let
\[
 \mathcal U_{n,d}\subset
 \mathbb P H^0(\CP^{n+1};\mathcal O(d))
\]
be the open set parametrising smooth degree-$d$ hypersurfaces, and let
\[
 \mu_X:\pi_1(\mathcal U_{n,d},X)\longrightarrow
 \MCG(X)
\]
be the monodromy homomorphism of the universal family.

\begin{maintheorem}\label{thm:threefold}
Let $X\subset\CP^4$ be a smooth homogeneous hypersurface of degree $d\geq3$,
and let $f\in\Diff^+(X)$. Then $f$ extends to a diffeomorphism of
$\CP^4$ if and only if $[f]\in\im(\mu_X)$.
\end{maintheorem}

\begin{corollary}\label{cor:threefold-infinite-index}
Let $X\subset\CP^4$ be a smooth homogeneous hypersurface of degree
$d\geq3$. The subgroup of $\MCG(X)$ consisting of mapping classes
that extend to diffeomorphisms of $\CP^4$ has infinite index.
\end{corollary}
\begin{proof}
By Theorem~\ref{thm:threefold}, this subgroup is $\im(\mu_X)$.
Hain's infinite-index result~\cite{Hain2025}, also recalled in
\cite[\S1]{RW}, gives the conclusion.
\end{proof}

Every orientation-preserving diffeomorphism of such a threefold
fixes $h$: indeed, $H^2(X;\Z)=\Z h$ and
$\langle h^3,[X]\rangle=d>0$.
By fibre transport and ambient isotopy extension, it suffices to prove the theorem for the
Fermat threefold. Randal-Williams \cite{RW} identifies its monodromy image
with the kernel of an obstruction $\kappa$ defined on the stabiliser of the
hypersurface tangential structure. We prove that an
extendable diffeomorphism preserves this structure and has zero
obstruction. The computation of Kalu\v{z}n\'y--Macko \cite{KM} implies
that the ambient extension is isotopic to the identity, so its
mapping torus is diffeomorphic to $\CP^4\times S^1$. We realise the
mapping torus of $f$ as the zero set of a section of a complex line
bundle. A homotopy of sections gives a structured bordism, and the Pontryagin--Thom construction gives
the required vanishing.

For surfaces, the extension criterion is cohomological; the proof
does not determine the geometric monodromy image in the full mapping
class group. For threefolds, Theorem~\ref{thm:threefold} identifies
that image with the extendable subgroup. The restriction $d\geq3$
is the range of the monodromy criterion used here;
see~\cite[Remark~1.1]{RW}.

Section~\ref{sec:families} reduces the extension and monodromy problems to the Fermat hypersurfaces.
Section~\ref{sec:surfaces} proves Theorem~\ref{thm:surface}.
Sections~\ref{sec:tangential}--\ref{sec:vanishing} prove
Theorem~\ref{thm:threefold}: we introduce the tangential structure,
interpret the monodromy obstruction in terms of mapping tori, and
construct the required bordism.

All manifolds and diffeomorphisms are smooth. Hypersurfaces carry
their complex orientations. We write $\eps r$ for a trivial real
bundle of rank $r$ and use $\pi_k$ for the stable homotopy groups of
a spectrum. We compose diffeomorphisms as $fg=f\circ g$.
The concatenation $\gamma*\delta$ traverses $\gamma$ and then
$\delta$, and $\bar\gamma$ denotes the reversed path.
For based loops, we use the multiplication
$[\gamma][\delta]=[\delta*\gamma]$; with this convention, fibre
transport defines a homomorphism to the mapping class group.

\subsection*{Acknowledgements}
The author thanks his advisor, Yang Su, for entrusting him with this project
and for patiently guiding him through the research and writing process.
He is grateful to Tenglin Hu for suggesting that he approach the extension
problem through monodromy. He also thanks Jianfeng Lin, whose talk introduced
him to Seiberg--Witten invariants, for pointing out the observation in
Remark~\ref{rem:quartic-extensions}.
This work was supported by the National Natural Science Foundation of China
(Grant No.~12471069).

\subsection*{AI declaration}
The author used GPT to help work out details of some proofs, identify and
correct some errors, revise the writing and prepare the figures. The author
takes full responsibility for the correctness of the paper.

\section{Some Recollections}\label{sec:families}

Let $X\subset\CP^{n+1}$ be a smooth homogeneous degree-$d$ hypersurface, with
$n=2$ or $3$. Put
$H=c_1(\mathcal O_{\CP^{n+1}}(1))$ and $h=i^*H$, where
$i:X\hookrightarrow\CP^{n+1}$ is the inclusion. It is known that
\begin{equation}\label{eq:common-normal}
 \nu_{X/\CP^{n+1}}\cong\mathcal O_X(d),\qquad
 c_1(\nu_{X/\CP^{n+1}})=dh,\qquad
 \langle h^n,[X]\rangle=d.
\end{equation}
The Lefschetz theorem implies that $X$ is simply connected and $H^2(X;\Z)$ is torsion-free. For
$n=3$, it also gives $H^2(X;\Z)=\Z h$.

The projection from the universal family $\mathcal X_{n,d}$ to $\mathcal U_{n,d}$ is
a smooth proper submersion, and thus a fibre bundle. Fibre transport defines a group homomorphism $\mu_X: \pi_1(\mathcal U_{n,d}, X)\to \MCG(X)$.

Since the discriminant complement $\mathcal U_{n,d}$ is path
connected, we may reduce to the case of Fermat hypersurfaces as follows.

\begin{lemma}\label{lem:fermat-reduction}
Let $X_0,X_1\subset\CP^{n+1}$ be smooth homogeneous hypersurfaces of the same
degree. There is an ambient diffeomorphism $\Phi$ isotopic to $\id_{\CP^{n+1}}$, with $\Phi(X_0)=X_1$.
Write $a=\Phi|_{X_0}$. Then
conjugation by $a$ identifies their extendable mapping classes and
their monodromy images.
More precisely, a diffeomorphism $f:X_1\to X_1$ extends if and only if $a^{-1}fa$ extends, and $[f]\in\im\mu_{X_1}$ if and only if $[a^{-1}fa]\in\im\mu_{X_0}$.
\end{lemma}
\begin{proof}
Choose a path $c$ in $\mathcal U_{n,d}$ from $X_0$ to $X_1$.
Fibre transport and isotopy extension give an ambient diffeomorphism
$\Phi$ isotopic to $\id_{\CP^{n+1}}$, whose restriction is $a$.
If $F$ extends $f$, then $\Phi^{-1}F\Phi$ extends $a^{-1}fa$, and conversely.
Change of basepoint along $c$ gives the following isomorphism of fundamental groups:
\[
 c_\#: \pi_1(\mathcal U_{n,d},X_1)
 \xrightarrow{\cong}\pi_1(\mathcal U_{n,d},X_0),
 \qquad [\gamma]\longmapsto[c*\gamma*\bar c].
\]
If $\mu_{X_1}([\gamma])=[m_\gamma]$, fibre transport along
$c*\gamma*\bar c$ is represented by $a^{-1}m_\gamma a$, so
\[
 \mu_{X_0}(c_\#([\gamma]))=[a^{-1}m_\gamma a].
\]
Since $c_\#$ is an isomorphism, conjugation
$[g]\mapsto[a^{-1}ga]$ carries $\im\mu_{X_1}$ onto
$\im\mu_{X_0}$.
\end{proof}

\section{Surfaces}\label{sec:surfaces}

Throughout this section, $X\subset\CP^3$ is a smooth homogeneous degree-$d$
surface and $f:X\to X$ is a diffeomorphism satisfying $f^*h=h$.
By \eqref{eq:common-normal}, this equality implies that $f$ preserves orientation.
We first realise its cohomological
action by monodromy. 
Composing with the inverse of this monodromy
gives a diffeomorphism acting trivially on cohomology, which we
extend by using a pseudo-isotopy.

\subsection{Cohomological monodromy}

We follow Beauville's notation.
Let $Q_X$ be the intersection form on $H^2(X;\Z)$, extended to
$H^2(X;\R)$. For $\epsilon=\pm1$, Beauville
\cite[\S2]{Beauville1986} defines the homomorphism from the group of isometries preserving $Q_X$ to $\{\pm 1\}$
\[
 \sigma_\epsilon:O(H^2(X;\R),Q_X)\longrightarrow\{\pm1\}
\]
characterised by
\[
 \sigma_\epsilon(s_v)=\epsilon\frac{Q_X(v,v)}{|Q_X(v,v)|},
 \qquad
 s_v(x)=x-2\frac{Q_X(x,v)}{Q_X(v,v)}v,
\]
where $v$ is nonisotropic and $s_v$ is the orthogonal reflection with respect to $v^\perp$.
For surfaces, the relevant character is $\sigma_{-1}$.

We recall how to compare orientations of different maximal positive-definite
subspaces; see \cite[\S25.1.1, p.~127]{Perutz}.
Fix an oriented maximal positive-definite subspace $P_0\subset H^2(X;\R)$, for instance that given by Hodge decomposition with a chosen metric,
and let $\pi_0:H^2(X;\R)\to P_0$ be the projection along $P_0^\perp$.
For any maximal positive-definite subspace $P$, the restriction
\[
 \pi_0|_P:P\xrightarrow{\cong}P_0
\]
is an isomorphism.
Equip $P$ with the orientation such that
this isomorphism preserves orientation. 
Thus the orientation of $P_0$ determines an orientation on every maximal positive-definite subspace.

An isometry $A$ need not preserve $P_0$. To compare the orientation
transported by $A$ with the chosen orientation of $A(P_0)$, we use
\[
 P_0\xrightarrow{A|_{P_0}}A(P_0)
 \xrightarrow{\pi_0|_{A(P_0)}}P_0.
\]
The sign of its determinant is independent of the choice of $P_0$.
If $Q_X(v,v)>0$, choose $P_0$ containing $v$; if $Q_X(v,v)<0$, choose $P_0\subset v^\perp$.
Thus $s_v$ reverses the positive orientation exactly when $Q_X(v,v)>0$, that is, when $\sigma_{-1}(s_v)=-1$.
Writing $A$ as a product of reflections, we obtain
\[
 \sigma_{-1}(A)=\operatorname{sgn}\det\bigl((\pi_0\circ A)|_{P_0}\bigr).
\]
Thus $\ker\sigma_{-1}$ consists precisely of the isometries preserving
the orientations of maximal positive-definite subspaces in this sense.

Write $O_h(H^2(X;\Z),Q_X)$ for the group of isometries
fixing $h$, and put $O_h^+=O_h\cap \ker\sigma_{-1}$. 
Define the cohomological monodromy homomorphism
$\alpha_X:\pi_1(\mathcal U_{2,d},X)\to O(H^2(X;\Z),Q_X)$ by
\[
 \alpha_X([\gamma])=(\mu_X([\gamma])^{-1})^*.
\]
The inverse compensates for the contravariance of pullback and does
not change the image.
Beauville determines $\im\alpha_X$ in \cite{Beauville1986}.
\begin{theorem}[Beauville {\cite[Th\'eor\`eme~2]{Beauville1986}}]\label{thm:beauville}
Let $X\subset\CP^3$ be a smooth surface of degree $d\geq1$. The
cohomological monodromy group of the universal family is
\begin{equation}\label{eq:surface-monodromy}
 \Gamma_{2,d}=\im\alpha_X=O_h^+(H^2(X;\Z),Q_X).
\end{equation}
Its index in $O_h(H^2(X;\Z),Q_X)$ is one for $d\leq3$ and two for
$d\geq4$.
\end{theorem}

\begin{proposition}\label{prop:surface-monodromy}
The isometry $f^*$ on $H^2(X;\Z)$ belongs to $\im \alpha_X$. 
In particular, there is a geometric monodromy $m:X\to X$ with $m^*=f^*$ on
$H^2(X;\Z)$.
\end{proposition}
\begin{proof}
Since $f$ preserves orientation and fixes $h$, we have
$f^*\in O_h$. For $d\leq3$, the claim follows from
Theorem~\ref{thm:beauville}.

Suppose $d\geq4$. Choose a K\"ahler metric on $X$ with K\"ahler form $\omega$, so that $H^{2,+}(X;\R)$ is a maximal positive-definite subspace of $H^2(X;\R)$.
Under the identification $H^{2,+}(X;\R)\cong\R[\omega]\oplus H^{0,2}(X)$, the complex homology orientation $o_J$ is given by $[\omega]$ on the first summand and the complex orientation on the second. 
This is the orientation of \cite[Remark~12.7 and~12.11]{SalamonSW}.
We must show that $f^*$ preserves the complex homology orientation $o_J$ of $H^{2,+}(X;\R)$ in the sense above.
The Chern class formula and the Hodge decomposition give
\[
 c_1(TX)=(4-d)h,\qquad
 b_2^+(X)=1+2\binom{d-1}{3}>1.
\]
Let $\mathfrak s_{\mathrm{can}}$ be the canonical $\SpinC$ structure. 
Its determinant class is $(4-d)h$; see \cite[Theorems~5.18 and~5.21]{SalamonSW}.
Any two $\SpinC$ structures differ by tensoring with a line bundle.
Tensoring by a line bundle of Chern class $a$ changes the determinant class by
$2a$. Since $H^2(X;\Z)$ has no $2$-torsion, a $\SpinC$ structure on $X$
is therefore determined by its determinant class. Hence
$f^*\mathfrak s_{\mathrm{can}}\cong\mathfrak s_{\mathrm{can}}$.

For the complex homology orientation $o_J$ on $H^{2,+}(X;\R)$, the canonical
Seiberg--Witten invariant is $\pm1$, with the sign depending on
conventions; see \cite[Theorem~12.9 and Remark~12.11]{SalamonSW}
or \cite{Taubes1994}. Naturality gives
\[
 \SW_{X,f^*o_J}(f^*\mathfrak s_{\mathrm{can}})
 =\SW_{X,o_J}(\mathfrak s_{\mathrm{can}}).
\]
Reversing the homology orientation on $H^{2,+}(X;\R)$ changes the sign of the Seiberg--Witten invariant.
Since $f^*\mathfrak s_{\mathrm{can}}
\cong\mathfrak s_{\mathrm{can}}$ and the invariant is nonzero, $f$
preserves the orientation $o_J$. 
Thus $f^*\in O_h^+=\Gamma_{2,d}$.
Choose a loop $\gamma$ with $\alpha_X([\gamma])=f^*$.
The inverse loop $\bar\gamma$ has a geometric monodromy $m$
satisfying $m^*=f^*$.
\end{proof}

\subsection{Pseudo-isotopy}

A \emph{smooth pseudo-isotopy} from $g_0$ to $g_1$ is a diffeomorphism
$K:X\times[0,1]\to X\times[0,1]$ restricting to $g_i$ at the
two ends.
By an isotopy relative to $X\times\{0,1\}$, we may arrange that
$K(x,t)=(g_i(x),t)$ for $t$ near $i=0,1$, and we use this convention
throughout. We use the following classification theorem of Kreck.

\begin{theorem}[Kreck {\cite[Theorem~1, $k=2$]{Kreck1979}}]\label{thm:kreck}
Let $Y$ be a closed, simply connected, oriented smooth four-manifold.
Two orientation-preserving diffeomorphisms $g_0,g_1:Y\to Y$ are smoothly
pseudo-isotopic if and only if they induce the same automorphism of
$H_2(Y;\Z)$.
\end{theorem}

We use Hatcher's pseudo-isotopy extension lemma in the following
form \cite[Lemma~3.2]{HatcherConcordance1973}. 

\begin{lemma}\label{lem:pseudo-extension}
Let $Y\subset\operatorname{int}(P)$ be a compact submanifold without
boundary and of positive codimension, and
let $U$ be an open neighbourhood of $Y$. Every smooth pseudo-isotopy $K$
of $Y$ with $K_0=\id_Y$ extends to a smooth pseudo-isotopy
of $P$ which is the identity on $(P\setminus U)\times[0,1]\cup P\times \{0\}$.
In particular, its endpoint $K_1$ extends to a diffeomorphism of $P$
supported in $U$.
\end{lemma}

\begin{proof}[Proof of Theorem~\ref{thm:surface}]
Suppose first that $F\in\Diff^+(\CP^3)$ extends $f$. Then
$F^*H^3= H^3\in H^6(\CP^3)$. Thus $F^*H=H$, and restriction gives $f^*h=h$.

Conversely, suppose $f^*h=h$, and choose $m$ as in
Proposition~\ref{prop:surface-monodromy}. By the isotopy extension
theorem \cite[Chapter~8, \S1]{Hirsch}, $m$ extends to a diffeomorphism
$\overline m$ isotopic to $\id_{\CP^3}$. Let
$\phi=m^{-1}f$. Then
\[
 \phi^*=f^*(m^{-1})^*=\id_{H^2(X;\Z)}.
\]
By Poincar\'e duality, $\phi$ also acts trivially on $H_2(X;\Z)$.
Theorem~\ref{thm:kreck} gives a smooth pseudo-isotopy $K$ from $\id_X$ to
$\phi$, and Lemma~\ref{lem:pseudo-extension} extends $K$ to a smooth pseudo-isotopy $\overline K$ of $\CP^3$. Denote its endpoint by
$\overline\phi = \overline K_1$. Then $F=\overline m\,\overline\phi$ extends
$f$ and both factors preserve orientation. Finally,
$c_1(\nu_{X/\CP^3})=dh$ and thus freeness of $H^2(X;\Z)$
implies the equivalent normal-bundle condition $f^*c_1(\nu_{X/\CP^3})=c_1(\nu_{X/\CP^3})$.
\end{proof}

\section{Tangential structures}\label{sec:tangential}

Throughout Sections~\ref{sec:tangential}--\ref{sec:vanishing}, let
$X\subset\CP^4$ be the Fermat threefold of degree $d\geq3$, and write
$\MCG_d=\pi_0\Diff^+(X)$ and $\mu=\mu_X$. By
Lemma~\ref{lem:fermat-reduction},
it suffices to prove Theorem~\ref{thm:threefold} for the Fermat hypersurface.

\subsection{The hypersurface tangential structure}

We recall the tangential structures used in \cite[\S\S3.1--3.2]{RW}.

\begin{definition}
A \emph{stable tangential structure} is a Serre fibration
$\bar\theta:B\to BO$. For a smooth $n$-dimensional manifold $N$, let
$\tau_N^s:N\to BO$ classify the stable tangent bundle $TN-\eps n$.
A \emph{$\bar\theta$-structure on $N$} is a lift
$\ell:N\to B$ satisfying $\bar\theta\circ\ell=\tau_N^s$.
\end{definition}

An arbitrary map $\bar\theta$ may be replaced by a Serre fibration.
Equivalently, a structure for the original map consists of a map
$\ell:N\to B$ together with a specific homotopy
$\bar\theta\circ\ell\simeq\tau_N^s$.

To describe the action of diffeomorphisms, we use a bundle-map model.
Let $\gamma_n\to BO(n)$ be the universal real $n$-plane bundle and
let $\gamma$ be the universal virtual real bundle of rank zero over
$BO$. The stabilisation map $\mathrm{st}_n:BO(n)\to BO$ satisfies
$\mathrm{st}_n^*\gamma=\gamma_n-\eps n$.
We define the corresponding $n$-dimensional tangential structure by the
homotopy-pullback square
\[
\begin{tikzcd}
 B_n\arrow[r,"p_n"]\arrow[d,"\theta"'] &
 B\arrow[d,"\bar\theta"]\\
 BO(n)\arrow[r,"\mathrm{st}_n"'] & BO.
\end{tikzcd}
\]
The map $\theta$ classifies the $n$-plane bundle $\theta^*\gamma_n\to B_n$.
We define the space of $\theta$-structures on $N$ to be the space of bundle maps
\[
 \Theta(N)=\Bun(TN,\theta^*\gamma_n),
\]
where a bundle map is a continuous map covering a map $N\to B_n$ restricting to a linear isomorphism on each fibre. Precomposing
with the differential defines a right action
\[
 \ell\cdot f=\ell\circ Df,\qquad f\in\Diff(N).
\]
This induces a right $\pi_0\Diff(N)$-action on $\pi_0\Theta(N)$.
Referring to \cite[Section~3.1]{RW}, for a chosen classifying map $\tau_N:N\to BO(n)$, the space
$\Theta(N)$ is weakly homotopy equivalent to the space of lifts of
$\tau_N$ along $\theta$. The homotopy-pullback square identifies the latter
with the space of stable lifts along $\bar\theta$. Thus the two
descriptions give equivalent models for the same structure. 
Randal-Williams uses these two models interchangeably.

For $X\subset\CP^4$, combine the normal bundle splitting $TX\oplus\mathcal O_X(d)\cong T(\CP^4)|_X$ with the Euler sequence for $\CP^4$ to obtain
\begin{equation}\label{eq:XEuler}
 TX\oplus\mathcal O_X(d)\oplus\underline\C
 \cong T(\CP^4)|_X\oplus\underline\C
 \cong\mathcal O_X(1)^{\oplus5}.
\end{equation}
Hence the reduced stable tangent bundle of $X$ is the restriction of
$(\mathcal O(1)^{\oplus5}-\mathcal O(d)-\underline\C^{\,4})_{\R}$.
Define
\[
 \bar\theta^{\hyp}:\CP^\infty
 \xrightarrow{\ \mathcal O(1)^{\oplus5}-\mathcal O(d)-\underline{\C}^{\,4}\ }BU
 \xrightarrow{\ r\ }BO,
\]
where $r$ is realification. Thus
\begin{equation}\label{eq:hyp-virtual-bundle}
 (\bar\theta^{\hyp})^*\gamma
 \cong \bigl(\mathcal O(1)^{\oplus5}-\mathcal O(d)-\underline{\C}^{\,4}\bigr)_{\R}.
\end{equation}
After realification, \eqref{eq:XEuler} supplies the homotopy in the
lifting diagram
\[
\begin{tikzcd}[column sep=large,row sep=large]
 & \CP^\infty\arrow[d,"\bar\theta^{\hyp}"]\\
 X\arrow[ur,hook,"i_\infty"]\arrow[r,"\tau_X^s"'] & BO,
\end{tikzcd}
\qquad
 i_\infty:X\xhookrightarrow{\ i\ }\CP^4\hookrightarrow\CP^\infty.
\]
This defines the canonical $\bar{\theta}^{\hyp}$-structure $\overline \ell_X^{\hyp}$ on $X$
as in \cite[\S3.2]{RW}: its underlying map to $\CP^\infty$ is
$i_\infty$, and its stable bundle identification is given by
\eqref{eq:XEuler}. Equivalently, after fibration replacement, the corresponding
lifting diagram commutes strictly.

Applying the preceding construction with $n=6$ and
$\bar\theta=\bar\theta^{\hyp}$ gives
$\theta^{\hyp}:B_6\to BO(6)$ and $p=p_6:B_6\to\CP^\infty$, with
\[
 (\theta^{\hyp})^*\gamma_6-\eps6
 \cong p^*(\bar\theta^{\hyp})^*\gamma.
\]
We can obtain a map $a_X:X\to B_6$ from the homotopy-pullback diagram such that
$p\circ a_X=i_\infty$ together with a bundle isomorphism
$TX\cong a_X^*(\theta^{\hyp})^*\gamma_6$. 
This determines the tangential structure $\ell =\ell_X^{\hyp}$ on $X$.
When considering the model
\[
 \Theta^{\hyp}(X)=\Bun(TX,(\theta^{\hyp})^*\gamma_6),
\]
we also write $\ell$ for the associated bundle map $TX\to (\theta^{\hyp})^*\gamma_6$.
Then the right $\Diff^+(X)$-action induces the $\MCG_d$-action on
$\pi_0\Theta^{\hyp}(X)$. Set
\begin{align*}
 M_d&=\im(\mu),\\
 E_d&=\{[f]\in\MCG_d:\ f\text{ extends to a diffeomorphism of }\CP^4\},\\
 S_d&=\Stab_{\MCG_d}([\ell]).
\end{align*}
Again by isotopy extension, clearly $M_d\subseteq E_d$.

\subsection{Extendable diffeomorphisms}

We first use the computation of $\pi_0\Diff^+(\CP^4)$ in \cite{KM}.
\begin{proposition}\label{prop:ambientisotopy}
If $f\in\Diff^+(X)$ extends to a diffeomorphism $F$ of $\CP^4$, then $F$ is
isotopic to $\id_{\CP^4}$.
\end{proposition}
\begin{proof}
Denote $H=c_1(\mathcal O_{\CP^4}(1))$ and $h=i^*H$.
Every diffeomorphism of $\CP^4$ preserves orientation: its action on
$H^2(\CP^4;\Z)$ sends $H$ to $\pm H$, so it fixes the generator $H^4$
of $H^8(\CP^4;\Z)$. 
By the Lefschetz hyperplane theorem, $H^2(X;\Z)=\Z h$ and
$i^*:H^2(\CP^4;\Z)\to H^2(X;\Z)$ is an isomorphism. Write $f^*h=\varepsilon h$, where $\varepsilon\in\{\pm1\}$.
Since $f$ preserves orientation, \eqref{eq:common-normal} gives
\[
 d=\langle f^*(h^3),[X]\rangle
  =\varepsilon^3\langle h^3,[X]\rangle=\varepsilon d.
\]
Thus $f^*h=h$, and hence $F^*H=H$. By \cite[Remark~2.7]{KM},
\[
 \pi_0\Diff^+(\CP^4)=\Z/2\{c\},
\]
where $c$ denotes complex conjugation. Since $c^*H=-H$, it follows that
$F$ is isotopic to the identity.
\end{proof}

We can now prove the following inclusions.
\begin{proposition}\label{prop:stabilizer}
\[
 M_d\subseteq E_d\subseteq S_d.
\]
\end{proposition}
\begin{proof}
It remains to prove $E_d\subseteq S_d$.
For $[f]\in E_d$, we must show that $\ell\circ Df$ is homotopic to $\ell$ in $\Theta^{\hyp}(X)$.
Let $F$ be an extension of
$f$. By Proposition~\ref{prop:ambientisotopy}, there is an isotopy
$F_t$ from $\id_{\CP^4}$ to $F$. Write the isomorphisms used in \eqref{eq:XEuler} as
\[
 \begin{aligned}
 \chi &:T(\CP^4)\oplus\underline\C
       \xrightarrow{\cong}\mathcal O_{\CP^4}(1)^{\oplus5},\\
 \sigma &:TX\oplus\mathcal O_X(1)^{\otimes d}
       \xrightarrow{\cong}i^*T(\CP^4).
 \end{aligned}
\]
Then their composition
\[
 \mathcal B=i^*\chi\circ(\sigma\oplus\id):
 TX\oplus\mathcal O_X(1)^{\otimes d}\oplus\underline\C
 \xrightarrow{\cong}\mathcal O_X(1)^{\oplus5}
\]
represents $\ell$. The tangent and normal bundle maps below are
understood over $\R$.

Transport in $\mathcal O_{\CP^4}(1)$ along the paths $t\mapsto F_t(x)$ gives a family of complex line bundle isomorphisms
$\rho_t:\mathcal O_{\CP^4}(1)\to F_t^*\mathcal O_{\CP^4}(1)$ with $\rho_0=\id$.
Regard the differential of $F_t$ as a bundle map over $\id_{\CP^4}$:
\[
 DF_t:T(\CP^4)\xrightarrow{\cong}F_t^*T(\CP^4),\qquad
 (x, v_x)\longmapsto\bigl(x,F_t(x), d(F_t)_x(v_x)\bigr).
\]
Since $F_t^*\underline\C\cong \underline\C$, we can define
\[
 \begin{gathered}
 A_t:T(\CP^4)\oplus\underline\C
       \xrightarrow{\cong}\mathcal O_{\CP^4}(1)^{\oplus5},\\
 A_t=(\rho_t^{\oplus5})^{-1}\circ F_t^*\chi
                 \circ(DF_t\oplus\id_{\underline\C}).
 \end{gathered}
\]
Since $A_0=\chi$, the family
$G_t=i^*A_t\circ(\sigma\oplus\id)$ gives a homotopy starting at
$\mathcal B$.

At $t=1$, the identity $F\circ i=i\circ f$ gives
\[
 \begin{gathered}
 (f^*\sigma)^{-1}\circ i^*DF\circ\sigma
   =\begin{pmatrix}Df&u\\0&n\end{pmatrix},\\
 n:\mathcal O_X(1)^{\otimes d}
       \xrightarrow{\cong}f^*\mathcal O_X(1)^{\otimes d}.
 \end{gathered}
\]
The lower-left block vanishes because $DF$ maps $T_xX$ to $T_{f(x)}X$.
Replacing $u$ by $(1-s)u$ gives a homotopy
through invertible block matrices to $Df\oplus n$.
Now $n$ is an orientation-preserving isomorphism
of real two-plane bundles. Thus
\[
 \bigl((\rho_1|_X)^{\otimes d}\bigr)^{-1}\circ n
\]
is an orientation-preserving automorphism of
$\mathcal O_X(1)^{\otimes d}$, where
$\rho_1|_X:\mathcal O_X(1)\to f^*\mathcal O_X(1)$.

For an oriented real two-plane bundle $V\to X$, choose a metric and let $P$ be its bundle of oriented orthonormal frames. By polar decomposition, its group of orientation-preserving automorphisms over $\id_X$ retracts onto the orthogonal gauge group $\mathcal G(P)$. The latter is the group of sections of $\Ad P=P\times_{SO(2)}SO(2)$, where $SO(2)$ acts by conjugation. Since $SO(2)$ is abelian, $\Ad P\cong X\times SO(2)$, so
\[
 \pi_0\Aut^+(V)\cong[X,SO(2)]\cong H^1(X;\Z)=0.
\]
It follows that $n$ is homotopic to $(\rho_1|_X)^{\otimes d}$ through orientation-preserving real bundle isomorphisms.

Consequently, $G_1$ is homotopic to
\[
 ((\rho_1|_X)^{\oplus5})^{-1}\circ f^*\mathcal B\circ
       (Df\oplus(\rho_1|_X)^{\otimes d}\oplus\id).
\]
Here $\rho_1|_X$ identifies $\mathcal O_X(1)$ with $f^*\mathcal O_X(1)$. With this identification, the composite above represents the stable structure underlying $\ell\circ Df$.
The homotopy of the underlying maps to $\CP^\infty$ is given by $F_t\circ i$ followed by the inclusion $\CP^4\hookrightarrow\CP^\infty$.
Together with $G_t$ and the endpoint homotopy above, this gives a homotopy of stable tangential
structures. In the bundle-map model, this gives
\[
 \ell\simeq\ell\circ Df
 \quad\text{in }\Theta^{\hyp}(X).
\]
Thus $[f]\in S_d$ as required.
\end{proof}

\section{The monodromy obstruction and mapping tori}\label{sec:obstruction}

\subsection{The obstruction \texorpdfstring{$\kappa$}{kappa}}

Our proof is based on the following result.
\begin{theorem}[Randal-Williams]\label{thm:RW}
For the degree-$d$ Fermat hypersurface, with $d\geq3$, there is an
exact sequence
\begin{equation}\label{eq:RWexact}
 1\longrightarrow M_d\longrightarrow S_d
       \xrightarrow{\ \kappa\ }C_d\longrightarrow1.
\end{equation}
Moreover,
\[
 C_d\cong
 \begin{cases}\Z/2&4\mid d,\\0&4\nmid d\end{cases}
 \ \oplus\
 \begin{cases}\Z/3&3\mid d,\\0&3\nmid d.\end{cases}
\]
\end{theorem}

The exact sequence is given in \cite[Theorem~5.1 and the following
paragraph; Lemma~5.9]{RW} and the finite obstruction group $C_d$ is
computed in \cite[Lemma~2.2]{RW}. In view of
Proposition~\ref{prop:stabilizer}, it remains to prove
$\kappa(E_d)=0$ for our main theorem. 
First let us explain the definition of $\kappa$ in \cite{RW}.

In the Borel construction $\Theta^{\hyp}(X)//\Diff^+(X)$, let
$\mathcal M_d^{\hyp}$ denote the component containing $(X,\ell)$. Write
\[
 \MCG_d^{\hyp}=\pi_1(\mathcal M_d^{\hyp},\ell).
\]
Then the fibration
\[
 \Theta^{\hyp}(X)\longrightarrow
 \Theta^{\hyp}(X)//\Diff^+(X)\longrightarrow B\Diff^+(X)
\]
gives the homotopy exact sequence
\[
 \begin{aligned}
 \pi_1(\Diff^+(X),\id)&
 \longrightarrow\pi_1(\Theta^{\hyp}(X),\ell)
 \longrightarrow\MCG_d^{\hyp}\\
 &\longrightarrow\MCG_d
 \overset{\curvearrowright}{\longrightarrow}\pi_0\Theta^{\hyp}(X),
 \end{aligned}
\]
where the last symbol denotes the action induced by precomposition
with the differential. Since the stabiliser of
$[\ell]$ is $S_d$, we obtain an exact sequence
\begin{equation}\label{eq:structured-exact}
 \pi_1(\Theta^{\hyp}(X),\ell)\longrightarrow\MCG_d^{\hyp}
       \xrightarrow{\ q\ }S_d\longrightarrow1.
\end{equation}
Recall that as the fundamental group of the Borel construction, an element of $\MCG_d^{\hyp}$ is represented by a pair $(\gamma,f)$,
where $f\in\Diff^+(X)$ and $\gamma$ is a path from $\ell$ to
$\ell\cdot f$. With this convention,
$q([(\gamma,f)])=[f]$.

Denote the Madsen–Tillmann spectra respectively by
\[
 \begin{aligned}
 \Mt&=\Th\bigl(-(\theta^{\hyp})^*\gamma_6\bigr),\\
 \Ms&=\Th\bigl(-(\bar\theta^{\hyp})^*\gamma\bigr).
 \end{aligned}
\]
The construction of \cite[\S5.1]{RW} uses the composite
\begin{equation}\label{eq:b}
 \begin{aligned}
 b:\MCG_d^{\hyp}&\longrightarrow H_1(\MCG_d^{\hyp};\Z)\\
 &\xrightarrow[\cong]{\ \alpha\ }\pi_1(\Mt)
       \longrightarrow\pi_7(\Ms).
 \end{aligned}
\end{equation}
Here $\pi_k$ denotes the stable homotopy group of a spectrum. The
middle isomorphism $\alpha$ is induced by the parametrised Pontryagin--Thom map
\cite[Proposition~5.2]{RW}; the last arrow is induced by stabilisation.

Let $P_d:\pi_7(\Ms)\to C_d$ be the homomorphism  in Randal-Williams' construction. For $d\geq3$, the commutative diagram in
\cite[\S5.4, p.~1996, immediately before Lemma~5.8]{RW} is given in our notation by
\[
\begin{tikzcd}[column sep=large,row sep=1.5em]
 H_1(\MCG_d^{\hyp};\Z) \arrow[r,"q_*"] \arrow[d,"\alpha"',"\cong"]
   & H_1(S_d;\Z) \arrow[r] \arrow[dd,dashed,two heads,"\kappa_{\ab}"] & 0 \\
 \pi_1(\Mt) \arrow[d,two heads] & & \\
 \pi_7(\Ms) \arrow[r,two heads,"P_d"'] & C_d &
\end{tikzcd}
\]
Here $P_d$ is the map $p_2\oplus p_3$ in that diagram, with target identified with $C_d$ by \cite[Lemma~5.9]{RW}. Composing the dashed arrow with the abelianisation $S_d\to H_1(S_d;\Z)$ gives $\kappa$. By \cite[\S5.1.2 and
Propositions~5.3 and~5.5]{RW},
$P_db(\widehat f)$ is independent of the path $\gamma$, and hence
of the structured lift $\widehat f=[(\gamma,f)]$ of $[f]\in S_d$.
Thus
\begin{equation}\label{eq:kappa}
 \kappa([f])=P_db(\widehat f),\qquad \kappa\circ q=P_d\circ b.
\end{equation}

\subsection{The vertical structure}\label{subsec:mapping-tori}

In the following subsections we identify $b$ with a mapping-torus construction, using the bounding
stable framing on the parameter circle.

Let $\widehat f=[(\gamma,f)]\in\MCG_d^{\hyp}$, represented by
$f\in\Diff^+(X)$ and a path
\begin{equation}\label{endpt}
 \gamma(t)=\ell_t\in\Bun(TX,(\theta^{\hyp})^*\gamma_6),
 \qquad \ell_0=\ell,\quad \ell_1=\ell\circ Df.
\end{equation}
Let $a_t:X\to B_6$ be the map covered by $\ell_t$. The mapping torus and its projection are
\[
 M_f=X\times[0,1]/(x,1)\sim(f(x),0),\qquad
 \pi:M_f\longrightarrow S^1,\quad [x,t]\longmapsto[t].
\]
Then the vertical tangent bundle is
\[
 T_\pi M_f=(TX\times[0,1])/(v_x,1)\sim(Df_xv_x,0).
\]
The endpoint condition \eqref{endpt} on $\ell_t$ ensures that
\begin{equation}\label{eq:vertical}
 a_\gamma([x,t])=a_t(x),\qquad
 \widehat\ell_\gamma([v_x,t])=(\ell_t)_x(v_x)
\end{equation}
are well-defined. This results in a map $a_\gamma:M_f\to B_6$ and a
bundle isomorphism
$T_\pi M_f\cong a_\gamma^*(\theta^{\hyp})^*\gamma_6$.
For a base $B$, write $\mathcal F^{\hyp}[B]$ for the concordance classes of structured $X$-bundles in the component of $(X,\ell)$. 
The classifying-space description gives $\mathcal F^{\hyp}[B]\cong[B,\mathcal M_d^{\hyp}]$; see \cite[\S2.2]{GRWguide}. 
With its fibre at $0$ identified with $(X,\ell)$, 
the structured bundle $M_f\to S^1$ is classified by the based loop $\widehat f\in\pi_1(\mathcal M_d^{\hyp},\ell)$.

\subsection{Collapse maps}

In this subsection we explain the parametrised Pontryagin--Thom construction of $\alpha$ used in the definition of $b$.
The parametrised Pontryagin--Thom map is the composition of a
fibrewise collapse and the Thom map induced by the tangential
structure \cite[\S4.2]{GRWguide}; see also \cite[Remark~1.11]{GRW14}. 
We apply this construction to the bundle $\pi:M_f\to S^1$ with the isomorphism $\widehat\ell_\gamma:T_\pi M_f\cong a_\gamma^*(\theta^{\hyp})^*\gamma_6$.

First, choose a fibrewise embedding
\[
 j:M_f\hookrightarrow S^1\times\R^N,\qquad \pr_1\circ j=\pi.
\]
Its vertical normal bundle satisfies
$\nu_j\oplus T_\pi M_f\cong\eps N$. Collapsing the complement of a
fibrewise tubular neighbourhood gives
\[
 c_j:S^1_+\wedge S^N\longrightarrow\Th(\nu_j),
\]
where $S^1_+$ denotes $S^1$ with a disjoint basepoint. Stabilisation and
desuspension give
\[
 \mathrm{PT}_\pi:\Sigma^\infty S^1_+
 \longrightarrow\Sigma^{-N}\Sigma^\infty\Th(\nu_j)
 \simeq(M_f)^{-T_\pi M_f}.
\]
Here the superscript denotes the Thom spectrum of the indicated
virtual bundle, following the notation in \cite{GRWguide}. 
The stable homotopy class of this map is independent
of the embedding and tubular neighbourhood.

Second, the bundle map in \eqref{eq:vertical} gives the pullback square
\[
 \begin{tikzcd}[column sep=large,row sep=large]
 T_\pi M_f\arrow[r,"\widehat\ell_\gamma"]\arrow[d]
   &(\theta^{\hyp})^*\gamma_6\arrow[d]\\
 M_f\arrow[r,"a_\gamma"']&B_6.
 \end{tikzcd}
\]
The induced map of Thom spectra is
\[
 \tau_\gamma:(M_f)^{-T_\pi M_f}
 \cong (M_f)^{a_\gamma^*(-(\theta^{\hyp})^*\gamma_6)}
 \longrightarrow B_6^{-(\theta^{\hyp})^*\gamma_6}=\Mt.
\]
Composing these two maps gives
\begin{equation}\label{eq:familyPT}
 \Phi_\gamma:\Sigma^\infty S^1_+
 \xrightarrow{\ \mathrm{PT}_\pi\ }(M_f)^{-T_\pi M_f}
 \xrightarrow{\ \tau_\gamma\ }\Mt.
\end{equation}
Its adjoint is a based map $g:S^1_+\to\Omega^\infty\Mt$ with $g(+)=0$, where $0$ denotes the zero element in the infinite loop space. 
On $S^1$, it gives a loop based at the Pontryagin--Thom image $g(t_0)$ of $(X,\ell)$, where $t_0=[0]$; see \cite[\S2.2]{GRWguide}. 
Translating this loop by $-g(t_0)$ gives a representative of $\alpha([\widehat f]_{\ab})\in\pi_1(\Mt)$, where $[\widehat f]_{\ab}$ denotes the image of $\widehat f$ in $H_1(\MCG_d^{\hyp};\Z)$.

The stable identification
$(\theta^{\hyp})^*\gamma_6-\eps6\cong p^*(\bar\theta^{\hyp})^*\gamma$
induces
\begin{equation}\label{eq:spectrumshift}
 \begin{gathered}
 \Mt\longrightarrow\Sigma^{-6}\Ms,\\
 \pi_1(\Mt)\longrightarrow\pi_1(\Sigma^{-6}\Ms)=\pi_7(\Ms).
 \end{gathered}
\end{equation}
Together, \eqref{eq:familyPT} and \eqref{eq:spectrumshift} describe
the homomorphism $b$.

\subsection{Bordism classes}\label{sec:normalization}

The Pontryagin--Thom theorem identifies $\pi_7(\Ms)$ with the bordism
group of closed seven-manifolds equipped with stable
$\bar\theta^{\hyp}$-tangential structures. Note that the negative virtual bundle
in the definition of $\Ms$ accounts for the passage from tangent to
normal data; see \cite[Theorem~2.7 and Remark~2.14]{Debray}.

Equip $S^1=\partial D^2$ with the boundary orientation and the stable framing
\[
 \varphi_\partial:TS^1\oplus\eps1\xrightarrow{\cong}\eps2
\]
induced by the standard framing of $TD^2$. Combining it with the
vertical structure gives
\[
 \begin{aligned}
 TM_f\oplus\eps1
 &\cong T_\pi M_f\oplus\pi^*(TS^1\oplus\eps1)\\
 &\xrightarrow{\ \widehat\ell_\gamma\oplus\pi^*\varphi_\partial\ }
 a_\gamma^*(\theta^{\hyp})^*\gamma_6\oplus\eps2.
 \end{aligned}
\]
Let
\[
 \lambda_{f,\gamma}:TM_f-\eps7
 \cong (pa_\gamma)^*(\bar\theta^{\hyp})^*\gamma
\]
be the resulting stable structure, and denote by $\lambda_0$ the
product structure on $X\times S^1$ obtained from $\ell$ and
$\varphi_\partial$.

\begin{lemma}\label{lem:normalization}
For $\widehat f=[(\gamma,f)]\in\MCG_d^{\hyp}$,
\begin{equation}\label{eq:normalized}
 b(\widehat f)=[M_f,\lambda_{f,\gamma}]\in\pi_7(\Ms).
\end{equation}
Moreover, $[X\times S^1,\lambda_0]=0$.
\end{lemma}
\begin{proof}
We identify the composite defining $b(\widehat f)$ with the Pontryagin--Thom collapse for an embedding of $M_f$, followed by the Thom map for $\lambda_{f,\gamma}$.

Let $s:\Sigma^6\Mt\to\Ms$ be the suspension of the stabilisation
map, and define $\Psi=s\circ\Sigma^6\Phi_\gamma$. 
Use the basepoint $t_0=[0]\in S^1$. The inclusion
$i:S^0=\{+,t_0\}\hookrightarrow S^1_+$ is a cofibration with
quotient map $q:S^1_+\to(S^1,t_0)$ and admits a retraction $r$
sending the whole circle to $t_0$. Since $r\circ i=\id$,
the homotopy long exact sequence after applying $\Sigma^\infty$
gives split short exact sequences
\[
 0\longrightarrow\pi_k(\Sph)
 \xrightarrow{i_*}\pi_k(\Sigma^\infty S^1_+)
 \xrightarrow{q_*}\pi_k(\Sigma\Sph)\longrightarrow0.
\]
The map $(r_*,q_*)$ identifies the middle term with
$\pi_k(\Sph)\oplus\pi_k(\Sigma\Sph)$ for every $k$.
Thus $(\Sigma^\infty r,\Sigma^\infty q)$ gives the stable
splitting $\Sigma^\infty S^1_+\simeq\Sph\vee\Sigma\Sph$.
Suspending six times gives
\[
 \Sigma^6\Sigma^\infty S^1_+
 \simeq\Sigma^6\Sph\vee\Sigma^7\Sph.
\]
Under this splitting, the restriction of $\Phi_\gamma$ to the $\Sph$ summand is adjoint to the point $g(t_0)$. Precomposing this restriction with $\Sigma^\infty r$ gives the constant loop at $g(t_0)$ on $S^1$.
Thus the restriction to the $\Sigma\Sph$ summand represents the translated loop $t\mapsto g(t)-g(t_0)$, whose class is $\alpha([\widehat f]_{\ab})$,
since the adjoint of $\Phi_\gamma$ is $g$.
By \eqref{eq:b}, suspending this restriction six times and composing with $s$ gives the restriction of $\Psi$ to the $\Sigma^7\Sph$ summand, which represents $b(\widehat f)$.

Choose the standard circle
$e:S^1=\partial D^2\hookrightarrow\R^2\subset\R^{k+1}$,
with the radial normal vector and $k-1$ constant normal vectors compatibly with $\varphi_\partial$.
Its Pontryagin--Thom collapse
$c_e:S^{k+1}\to S^1_+\wedge S^k$ stabilises, after desuspending
$k$ times, to
\[
 u_\partial:\Sigma\Sph\longrightarrow\Sigma^\infty S^1_+.
\]
Under the splitting $\Sigma^\infty S^1_+\simeq\Sph\vee\Sigma\Sph$, we have $u_\partial=(0,\id)$. Indeed,
the first component is represented by $(r\wedge\id)\circ c_e$ in finite dimension.
For $k=1$, this is a map $S^2\to S^1$, which is nullhomotopic
since $\pi_2(S^1)=0$. Adding the remaining constant normal vectors
suspends this map $k-1$ times, so its stable class is zero.
For the second component, consider
\[
 S^{k+1}\xrightarrow{\ c_e\ }S^1_+\wedge S^k
 \xrightarrow{\ q\wedge\id\ }(S^1,t_0)\wedge S^k
 \cong S^{k+1}.
\]
A target point represented by $(t,v)$ with $t\ne t_0$ and
$v\in\R^k$ has a unique preimage in the tubular neighbourhood,
with local degree $+1$ in the compatible orientations.
Thus this composition has degree $+1$, and its stable class is the
identity. Hence $u_\partial=(0,\id)$.

For the composite embedding
\[
 J:M_f\xrightarrow{\ j\ }S^1\times\R^N
 \xrightarrow{\ e\times\id\ }\R^{k+1}\times\R^N,
\]
the normal bundles split as
\[
 \nu_J\cong\nu_j\oplus j^*\nu_{e\times\id}
 \cong\nu_j\oplus\pi^*\nu_e
 \cong\nu_j\oplus\eps k.
\]
With compatible tubular neighbourhoods, the collapse for $J$ is the composite of $c_e\wedge\id_{S^N}$ and $\id_{S^k}\wedge c_j$, after the canonical permutation of smash factors:
\begin{center}
\begin{tikzpicture}[x=1cm,y=1cm,>=stealth,font=\small]
  \fill[black!3] (-4,-1.4) rectangle (4,1.6);
  \fill[black!10] (-4,-.55) rectangle (4,.55);
  \fill[black!25] (-1,-.55) rectangle (1,.55);
  \draw[densely dashed,black!45] (-4,.55)--(4,.55);
  \draw[densely dashed,black!45] (-4,-.55)--(4,-.55);
  \draw[densely dashed,black!60] (-1,-.55)--(-1,.55);
  \draw[densely dashed,black!60] (1,-.55)--(1,.55);
  \draw[->,black!60] (-4.2,0)--(4.4,0)
    node[right,text=black] {$\R^{N-6}$};
  \draw[->,black!60] (0,-1.5)--(0,1.9)
    node[above,text=black] {$\R^k$};
  \fill (0,0) circle (1.2pt);
  \node[below left] at (0,0) {$x$};
  \node at (.57,.3) {$\nu_J$};
  \fill (-2.6,1.1) circle (1.2pt);
  \fill (-2.6,-.22) circle (1.2pt);
  \node (basepoint) at (3.7,-2) {$*$};
  \draw[->,densely dashed] (-2.6,1.1)
    .. controls (3.5,2.15) and (5.2,.4) .. (basepoint.north)
    node[pos=.35,above,fill=white,inner sep=2pt]
    {$c_e\wedge\id_{S^N}$};
  \draw[->,densely dashed] (-2.6,-.22)
    .. controls (-3.7,-2) and (.9,-2.1) .. (basepoint.west)
    node[pos=.55,below,fill=white,inner sep=2pt]
    {$\id_{S^k}\wedge c_j$};
\end{tikzpicture}
\par\smallskip
\begin{minipage}{.94\linewidth}
\small
A normal slice at $x\in M_f$. The light and dark grey regions are the
intersections with the tubular neighbourhoods of
$(e\times\id)(S^1\times\R^N)$ and $J(M_f)$, respectively.
The horizontal space is $\R^{N-6}$ since the fibres of $M_f\to S^1$
have dimension six. Both dashed arrows indicate identification with
the same basepoint.
\end{minipage}
\end{center}
After stabilisation and composition with the Thom map, the collapse for $J$ gives
\[
 \Sigma^7\Sph\xrightarrow{\ \Sigma^6u_\partial\ }
 \Sigma^6\Sigma^\infty S^1_+
 \xrightarrow{\ \Psi\ }\Ms.
\]
The induced stable tangential structure is $\lambda_{f,\gamma}$. Since
$u_\partial=(0,\id)$, this composition is exactly the restriction of $\Psi$ to the
$\Sigma^7\Sph$ summand, and thus equals $b(\widehat f)$. This proves \eqref{eq:normalized}. Finally, $\lambda_0$ extends
over $X\times D^2$, so its boundary class $[X\times S^1,\lambda_0]$ vanishes.
\end{proof}

This description agrees with the mapping-torus interpretation in
\cite[Lemma~5.8]{RW}; compare \cite[Lemma~5.1]{GRW16}.

\section{Vanishing of the obstruction}\label{sec:vanishing}

We now construct a bordism to show that the monodromy obstruction $\kappa$
vanishes for an extendable diffeomorphism.

\begin{lemma}[Kucharz--Kurdyka, {\cite[Lemma~8.20]{KK}}]\label{lem:divisor}
Let $Z$ be a smooth manifold and let $Y\subset Z$ be a closed smooth
submanifold of codimension two with oriented normal bundle. If a
smooth complex line bundle $\lambda\to Z$ satisfies
\[
 c_1(\lambda)=[Y]_Z\in H^2(Z;\Z),
\]
then it admits a smooth section transverse to the zero section with
zero set $Y$ and the prescribed normal orientation.
\end{lemma}

Here $[Y]_Z$ is the image of the Thom class in $H^2(Z;\Z)$.
For closed oriented $Z$, it equals $\PD_Z[Y]$ with our orientation
conventions.

\begin{proposition}\label{prop:geometric}
Suppose that $f\in\Diff^+(X)$ admits an extension $F$ isotopic to
$\id_{\CP^4}$. Then there exist structured lifts
$\widehat f,\widehat{\id}\in\MCG_d^{\hyp}$ of $[f]$ and $[\id_X]$
such that
\[
 b(\widehat f)=b(\widehat{\id})\in\pi_7(\Ms).
\]
Consequently, $\kappa([f])=0$.
\end{proposition}

\begin{proof}
We use the bordism interpretation of $b(\widehat f)$ and $b(\widehat{\id})$. Choose an isotopy $F_t$ from $\id_{\CP^4}$ to
$F$, constant near its endpoints. Still using the convention of
Section~\ref{subsec:mapping-tori}, we define
\[
 M_F=\CP^4\times[0,1]/(x,1)\sim(F(x),0),\qquad M_f\subset M_F.
\]
The isotopy $F_t$ defines a level-wise diffeomorphism
\[
 \Psi:M_F\xrightarrow{\cong}Z:=\CP^4\times S^1,\qquad
 \Psi([x,t])=(F_t(x),[t]).
\]
Let $Y=\Psi(M_f)$ and $Y_0=X\times S^1$.
The complex normal orientation of $X\subset\CP^4$ descends to an
orientation of the normal bundle of $M_f\subset M_F$, since $F$
and $f$ preserve orientation. Transport this orientation to $Y$
using $\Psi$, and give $Y_0$ the product complex normal orientation.
Since $F_0=\id_{\CP^4}$, both $Y$ and $Y_0$ meet the base slice
$\CP^4\times\{0\}$ transversely in $X\times\{0\}$.
Choose a projective line $L\cong\CP^1$ transverse to $X$ in $\CP^4$.
Then $L\cap X$ consists of $d$ points,
each with positive local intersection number. Hence
\[
 \bigl\langle\PD_Z[Y],[L\times\{0\}]\bigr\rangle
 =\bigl\langle\PD_Z[Y_0],[L\times\{0\}]\bigr\rangle=d.
\]
By the K\"unneth formula, $H_2(Z;\Z)$ is generated by $[L\times \{0\}]$. The two intersection numbers therefore give
\[
 \PD_Z[Y]=d\pr_{\CP^4}^*H
 =c_1(\mathcal L^{\otimes d})=\PD_Z[Y_0],
 \qquad\text{where}~ \mathcal L=\pr_{\CP^4}^*\mathcal O_{\CP^4}(1).
\]
By Lemma~\ref{lem:divisor}, there are transverse sections $s_Y$ and $s_0$
of $\mathcal L^{\otimes d}$ whose zero sets are $Y$ and $Y_0$,
respectively, with these prescribed normal orientations.

Let $q_Z:Z\times[0,1]\to Z$ be the projection, and choose a smooth
function $\chi:[0,1]\to[0,1]$ equal to $0$ near $0$ and to $1$
near $1$. Regard
\[
 \sigma(z,u)=(1-\chi(u))s_Y(z)+\chi(u)s_0(z)
\]
as a section of the bundle $q_Z^*\mathcal L^{\otimes d} \to Z\times [0, 1]$, using the canonical
identification of its fibre at $(z,u)$ with
$(\mathcal L^{\otimes d})_z$. By relative transversality, we may perturb
$\sigma$ away from the two ends to make it transverse to the zero section.
Its zero locus
\[
 W=\sigma^{-1}(0)\subset Z\times[0,1]
\]
is a compact eight-dimensional bordism from $Y$ to $Y_0$. As the zero locus of a section $\sigma$, its normal bundle in $Z\times [0, 1]$ is isomorphic to
$(q_Z^*\mathcal L^{\otimes d})_{\R}|_W$.

To equip $W$ with a stable tangential structure, we identify
$S^1\times[0,1]$ with an annulus in $\R^2$ and take its tangent
framing. The induced stable framing on each boundary circle is $\varphi_\partial$,
with the usual incoming and outgoing boundary conventions. We obtain bundle isomorphisms
\begin{equation}\label{eq:Wstr}
 \begin{aligned}
 TW\oplus(q_Z^*\mathcal L^{\otimes d})_{\R}|_W
 &\cong q_Z^*\pr_{\CP^4}^*T(\CP^4)|_W\oplus\eps2\\
 &\cong(q_Z^*\mathcal L^{\oplus5})_{\R}|_W.
 \end{aligned}
\end{equation}
Thus the projection $g_W:W\to\CP^4\hookrightarrow\CP^\infty$
and this stable isomorphism define a stable $\bar\theta^{\hyp}$-structure
\[
 \lambda_W:TW-\eps8\cong
 g_W^*(\bar\theta^{\hyp})^*\gamma.
\]

The boundary structure $\lambda_Y$ is obtained by restricting
\eqref{eq:Wstr} to $Y$ and using the collar identification
$TW|_Y\cong TY\oplus\eps1$.
Its underlying map is $g_Y=g_W|_Y$. More explicitly, the restricted
isomorphism is
\[
 \begin{aligned}
 TY\oplus(\mathcal L^{\otimes d})_{\R}|_Y\oplus\eps1
 &\cong TW|_Y\oplus(q_Z^*\mathcal L^{\otimes d})_{\R}|_Y\\
 &\cong(\pr_{\CP^4}|_Y)^*T(\CP^4)\oplus\eps2\\
 &\cong(\mathcal L^{\oplus5})_{\R}|_Y,
 \end{aligned}
\]
which represents $\lambda_Y:TY-\eps7\cong
 g_Y^*(\bar\theta^{\hyp})^*\gamma$. 
Write $\lambda'_0$ for the analogous boundary structure on $Y_0$.

We compare $\lambda_Y$ with the mapping-torus structure of Section~\ref{subsec:mapping-tori}.
We first recover a vertical tangential structure from $\lambda_Y$,
then cut open the mapping torus to obtain a path of structures on $X$.
We will compare its initial value $\ell'_0$ with the fixed structure
$\ell$ defined in Section~\ref{sec:tangential} by \eqref{eq:XEuler}.

Choose a splitting
$TY\cong T_\pi Y\oplus\pi^*TS^1$ and use $\pi^*\varphi_\partial$
to identify $\pi^*TS^1\oplus\eps1$ with $\eps2$.
The isomorphism representing $\lambda_Y$ above then gives
\[
 \begin{aligned}
 T_\pi Y\oplus(\mathcal L^{\otimes d})_{\R}|_Y\oplus\eps2
 &\cong TY\oplus(\mathcal L^{\otimes d})_{\R}|_Y\oplus\eps1\\
 &\cong(\mathcal L^{\oplus5})_{\R}|_Y.
 \end{aligned}
\]
This defines a stable vertical structure
$T_\pi Y-\eps6\simeq g_Y^*(\bar\theta^{\hyp})^*\gamma$.
By the homotopy-pullback definition of $B_6$, it determines a
$\theta^{\hyp}$-structure
$\alpha_Y:T_\pi Y\to(\theta^{\hyp})^*\gamma_6$.
Combining $\alpha_Y$ with the same $\pi^*\varphi_\partial$
recovers $\lambda_Y$ up to homotopy.
The same construction applies to $Y_0$.

Then we pull this vertical structure back to $M_f$ and cut open the mapping
torus. More explicitly, put $q_t(x)=\Psi([x,t])$ and
$\ell'_t=\alpha_Y\circ Dq_t$. Since $q_1=q_0\circ f$, we have
\[
 \ell'_1=\ell'_0\circ Df.
\]
Thus $\gamma'(t)=\ell'_t$ is a path from $\ell'=\ell'_0$ to
$\ell'\cdot f$. Gluing this family as in \eqref{eq:vertical}
recovers the pullback of $\alpha_Y$ to $M_f$. Consequently, the
stable mapping-torus structure obtained from this family together with
$\varphi_\partial$ is precisely the pullback of $\lambda_Y$, up to
homotopy.

It remains to compare $\ell'$ with the fixed structure $\ell$.
On the base fibre $X\times\{0\}$, the restriction of $g_Y$ is $i_\infty$.
Using the same splitting $T(\CP^4)|_X\cong TX\oplus \nu_{X/\CP^4}$ and the fixed
splitting of the Euler exact sequence, we can represent $\ell'$ and $\ell$ by
the composition of real bundle isomorphisms
\[
 \begin{aligned}
 TX\oplus\mathcal O_X(d)_{\R}\oplus\eps2
 &\cong TX\oplus\nu_{X/\CP^4}\oplus\eps2\\
 &\cong T(\CP^4)|_X\oplus\eps2\\
 &\cong\bigl(\mathcal O_X(1)^{\oplus5}\bigr)_{\R}.
 \end{aligned}
\]
Only the first isomorphism differs. For $\ell'$, the map from $\mathcal O_X(d)_{\R}$ to $\nu_{X/\CP^4}$ is the inverse of the real normal derivative of $s_Y$ on the base slice; for $\ell$, it is the inverse of the complex-linear normal derivative of the defining polynomial $P$. Comparing these normal identifications gives an
orientation-preserving automorphism of $\nu_{X/\CP^4}$. As in the proof of 
Proposition~\ref{prop:stabilizer},
\[
 \pi_0\Aut^+(\nu_{X/\CP^4})\cong[X,SO(2)]\cong H^1(X;\Z)=0.
\]
Keeping the splitting of the Euler sequence fixed, the homotopy
between the two identifications of $\nu_{X/\CP^4}$ gives a homotopy from $\ell$ to
$\ell'$. The same argument applies to $Y_0$.

If $\delta$ is a path from $\ell$ to $\ell'$, then
\[
 \gamma=\delta*\gamma'*\overline{\delta\cdot f}
\]
runs from $\ell$ to $\ell\cdot f$, and defines a lift
$\widehat f=[(\gamma,f)]$.
Change of basepoint along $\delta$ identifies the loop represented by $(\gamma',f)$ at $\ell'$ with the loop represented by $(\gamma,f)$ at $\ell$. They therefore determine the same class in $H_1(\mathcal M_d^{\hyp};\Z)$ and hence the same image under $b$ by \eqref{eq:b}.
The product boundary similarly defines a
lift $\widehat{\id}$ of $[\id_X]$.
Lemma~\ref{lem:normalization} and the bordism $W$ therefore give
\[
 b(\widehat f)=[Y,\lambda_Y]
 =[X\times S^1,\lambda'_0]=b(\widehat{\id})
 \quad\text{in }\pi_7(\Ms).
\]
Finally, \eqref{eq:kappa} gives
$P_d b(\widehat{\id})=\kappa([\id_X])=0$ since $[\id_X]$ is the identity in $S_d$. Applying $P_d$ to the preceding equality gives
$\kappa([f])=0$.
\end{proof}

\begin{proof}[Proof of Theorem~\ref{thm:threefold}]
By Proposition~\ref{prop:stabilizer}, $M_d\subseteq E_d\subseteq S_d$.
For $[f]\in E_d$, Proposition~\ref{prop:ambientisotopy} provides an
extension isotopic to the ambient identity, and
Proposition~\ref{prop:geometric} gives $\kappa([f])=0$.
Exactness of \eqref{eq:RWexact} yields
\[
 M_d\subseteq E_d\subseteq\ker\kappa=M_d.
\]
Thus $E_d=M_d$ for the Fermat threefold. The result for an arbitrary
smooth degree-$d$ hypersurface follows from Section~\ref{sec:families}.
\end{proof}

\end{document}